\documentclass[12pt,reqno]{article}
\usepackage[usenames]{color}
\usepackage{amsmath}
\usepackage{amssymb}
\usepackage{amsthm}
\usepackage{float}
\definecolor{webgreen}{rgb}{0,.5,0}
\definecolor{webbrown}{rgb}{.6,0,0}
\usepackage[colorlinks=true,linkcolor=webgreen,filecolor=webbrown,citecolor=webgreen]{hyperref}
\usepackage{tikz}
\usetikzlibrary{arrows.meta,positioning,calc}
\definecolor{RNApair}{RGB}{26,91,104}
\definecolor{RNApeak}{RGB}{160,95,20}
\definecolor{RNAfree}{RGB}{88,105,109}
\tikzset{
  rna path/.style={draw=RNApair,line width=0.95pt,line cap=round,line join=round},
  rna peak/.style={circle,draw=RNApeak,fill=white,line width=0.8pt,inner sep=1.9pt},
  rna baseline/.style={draw=black!35,line width=0.4pt},
  rna required/.style={draw=RNApeak,line width=1.7pt,line cap=round},
  rna optional/.style={draw=RNAfree,line width=1.05pt,dashed,line cap=round},
  rna arrow/.style={-{Stealth[length=2.2mm]},draw=black!65,line width=.55pt},
  rna gap/.style={draw=black!55,dashed,rounded corners=1pt,minimum width=7mm,minimum height=5.5mm,inner sep=1pt},
  rna peakgap/.style={rna gap,draw=RNApeak,solid,fill=RNApeak!9,line width=.7pt},
  rna note/.style={font=\footnotesize,align=center}
}

\newcommand{\seqnum}[1]{\href{https://oeis.org/#1}{\textup{\underline{#1}}}}

\newcommand{\Nar}{\mathcal{N}}

\theoremstyle{plain}
\newtheorem{theorem}{Theorem}
\newtheorem{corollary}{Corollary}
\newtheorem{lemma}{Lemma}

\newtheorem{conjecture}{Conjecture}
\theoremstyle{definition}
\newtheorem{definition}{Definition}
\newtheorem{example}{Example}
\newtheorem{remark}{Remark}
\theoremstyle{plain}
\newtheorem*{theorem*}{Theorem A}

\begin{document}

\begin{center}
\vskip 1cm{\LARGE\bf
Counting RNA Secondary Structures:\\
\vskip .1in
Dyck Skeletons, Column Shifts, and\\
\vskip .1in
Catalan-Leading Row Polynomials}
\vskip 1cm
\large

Ifeyinwa Madu and Idowu Longe\\
Department of Mathematics\\
Morgan State University\\
Baltimore, Maryland 21251, USA\\
\texttt{ifeyinwa.madu@morgan.edu}\\
\texttt{idowu.longe@morgan.edu}
Corresponding author: Ifeyinwa Madu\\
\texttt{ifeyinwa.madu@morgan.edu}
\end{center}

\vskip .2 in

\begin{abstract}
We study the enumeration of RNA secondary structures by length, number of base pairs, and number of hairpins. Deleting the unpaired bases from a structure gives a Dyck path, which we call its skeleton. By counting the ways of reinserting the unpaired bases, we obtain a product of a Narayana number and a binomial coefficient, valid for any positive minimum hairpin length. This product occurs in an earlier proof of Do\v{s}li\'c, Svrtan, and Veljan. We use it to obtain the joint generating function, recover the enumeration by base pairs, and express the RNA numbers in terms of the Narayana numbers and the even columns of Pascal's triangle. We further show that the triangles indexed by length and number of hairpins, for different minimum hairpin lengths, are column shifts of a single array. For each fixed excess length, the corresponding row is a polynomial in the number of hairpins, with a Catalan number divided by a factorial as its leading coefficient. We also determine a family of linear factors of these polynomials.
\end{abstract}

\section{Introduction}\label{sec:intro}

Dyck paths are the classical model for fully paired noncrossing RNA secondary structures. Waterman \cite{Waterman1978} and Stein and Waterman \cite{SteinWaterman1979} extended this model to secondary structures that contain unpaired bases, using Motzkin-type paths whose horizontal steps record the unpaired bases. When every hairpin loop must contain at least one unpaired base, the resulting RNA numbers $(r_n)_{n\geq 0}$ are
\begin{equation*}
1, 1, 1, 2, 4, 8, 17, 37, 82, 185, 423, 978, \ldots,
\end{equation*}
which form sequence \seqnum{A004148} of the On-Line Encyclopedia of Integer Sequences (OEIS) \cite{OEIS}. Nkwanta \cite{Nkwanta2008} studied these numbers through Riordan arrays.

A \emph{hairpin} of a structure is a base pair that encloses no other base pair. Bu, Kauers, and Zeilberger \cite{BuKauersZeilberger2026} recently studied the joint distribution of hairpins and base pairs, and they obtained the trivariate generating function of the numbers $A(n,h,k)$ of structures of length $n$ with $h$ hairpins and $k$ base pairs as an algebraic function. We use a binomial--Narayana expression for these numbers in the model of Definition~\ref{def:structure}.

\begin{theorem*}
Let $\ell\geq 1$, and let $A_\ell(n,h,k)$ denote the number of RNA secondary structures of length $n$ with $h$ hairpins and $k$ base pairs in which every hairpin loop contains at least $\ell$ unpaired bases. Then
\begin{equation*}
A_\ell(n,h,k)=N(k,h)\binom{n-\ell h}{2k},
\end{equation*}
where $N(k,h)$ denotes the Narayana numbers \seqnum{A001263}. In particular, $A(n,h,k)=N(k,h)\binom{n-h}{2k}$ for canonical structures.
\end{theorem*}

Theorem A is restated as Theorem~\ref{thm:hairpins} in Section~\ref{subsec:hairpins}, and Remark~\ref{rem:bkz} compares it with the generating function of Bu, Kauers, and Zeilberger. Summing over $h$ recovers the formula of Schmitt and Waterman \cite{SchmittWaterman1994} for the number of structures with $k$ base pairs, and summing over both statistics expresses $r_n$ through the Narayana numbers and the even columns of Pascal's triangle (Theorem~\ref{thm:narayana}). Hofacker, Schuster, and Stadler \cite{HofackerSchusterStadler1998} studied structural statistics of RNA secondary structures, including loop parameters.

Barrett, Li, and Reidys \cite{BarrettLiReidys2016} studied $r$-canonical RNA secondary structures with
minimum arc length $\lambda$. For $r=1$, their Theorem~6 gives
\begin{equation*}
s_{\lambda}^{[1]}(n,l)=\sum_{k=1}^{l}N(l,k)\binom{n-(\lambda-1)k}{2l},
\end{equation*}
where their index $k$ counts the $1$-arcs of the matching obtained by
deleting the unpaired vertices. These correspond to the hairpins in our formulation, while $\lambda-1$
corresponds to the minimum hairpin length $\ell$. Therefore their summand agrees with our expression in
Theorem~\ref{thm:hairpins}. Their proof also follows the same combinatorial principle of removing unpaired
vertices, applying Narayana enumeration, and reinserting the unpaired vertices.

An earlier enumeration was obtained by Do\v{s}li\'c, Svrtan, and Veljan. Their Theorem~3.1 \cite{DoslicSvrtanVeljan2004} states that the number of secondary structures of size $n$, rank $\ell$, and order $k$ is
\begin{equation*}
\sum_{p=1}^{k}N(k,p)\binom{n-\ell p}{2k},
\end{equation*}
and their proof counts, for each $p$, the structures whose Dyck path has exactly $p$ peaks. The product in Theorem~A is therefore the summand established there, by the same insertion argument.

Their theorem sums over the number of hairpins. Here we retain this statistic and develop the joint generating function for arbitrary minimum hairpin length $\ell$. This formulation connects the resulting triangles to
\seqnum{A089741} and the two OEIS contributions \seqnum{A404143} and \seqnum{A404144}, provides the
uniform generating function in \eqref{eq:hairpingf}, and establishes the exact relationship with the
generating function of Bu, Kauers, and Zeilberger in Remark~\ref{rem:bkz}.

In our construction, the Dyck path serves as the skeleton of the RNA structure. Its peaks correspond to the hairpins of the structure, and at least $\ell$ unpaired bases are inserted into each peak gap. Choi, Rim, and Um \cite{ChoiRimUm2019} used Narayana numbers to enumerate RNA abstract shapes.

Section~\ref{sec:prelim} collects the background on RNA structures, and Section~\ref{sec:skeleton} contains the skeleton model and the counts by base pairs and hairpins. Section~\ref{subsec:shifts} shows that the triangles for different $\ell$ are column shifts of one array and studies the polynomials in its rows.

\section{Preliminaries}\label{sec:prelim}

\subsection{Notation and Riordan arrays}\label{subsec:riordan}

The ordinary generating function of a sequence $(f_n)$ is the formal power series
$f(z)=\sum_{k\geq 0}f_kz^k$, and $[z^k]f(z)$ denotes the coefficient of $z^k$ in $f(z)$ \cite{Wilf2006}. We work with Riordan matrices over $\mathbb{C}$ \cite{Shapiro1991}.

\begin{definition}[Riordan matrix \cite{Shapiro1991}]\label{def:riordan}
An infinite matrix $L=(l_{n,k})_{n,k\geq 0}$ with entries in $\mathbb{C}$ is called a
\emph{Riordan matrix} if its $k$th column satisfies
\begin{equation*}
\sum_{n\geq 0}l_{n,k}\,z^n=g(z)\cdot f(z)^k,
\end{equation*}
where $g(z)=g_0+g_1z+g_2z^2+\cdots$ $(g_0\neq 0)$ and $f(z)=f_1z+f_2z^2+f_3z^3+\cdots$ $(f_1\neq 0)$
belong to the ring of formal power series $\mathbb{C}[[z]]$. Thus $L$ is determined by the two generating
functions $g(z)$ and $f(z)$, and we write $L=\bigl(g(z),f(z)\bigr)$. A Riordan matrix is also called a
\emph{proper Riordan array}.
\end{definition}

We use the notation $L=(g,f)$ for the pair $\bigl(g(z),f(z)\bigr)$. The leftmost column is indexed by $0$ and has generating function $g(z)$. Each successive column is obtained by multiplying the preceding column generating function by $f(z)$.

Shapiro, Getu, Woan, and Woodson \cite{Shapiro1991} introduced the Riordan group; see also the book of
Barry \cite{Barry2016}. Riordan arrays multiply by the rule $(g,f)(u,v)=\bigl(g\cdot(u\circ f),\,v\circ f\bigr)$,
with identity $I=(1,z)$, and the row sums of $(g,f)$ have generating function $g(z)/(1-f(z))$.

The Pascal array $P=\bigl(1/(1-z),\,z/(1-z)\bigr)$, sequence \seqnum{A007318}, has entries
$P_{n,k}=\binom{n}{k}$, and its $k$th column has generating function $z^k/(1-z)^{k+1}$. Throughout the counting formulas, we take $\binom{a}{b}=0$ for integer indices whenever $b<0$ or $a<b$, and set $P_{a,b}=0$ when $a<0$. The polynomial interpretation of binomial coefficients used in Section~\ref{subsec:shifts} will be specified separately.

Nkwanta \cite{Nkwanta2008} studied the RNA numbers of Section~\ref{subsec:rna} through the Riordan arrays
$\bigl(s(z),zs(z)\bigr)$ and $\bigl((s(z)-1)/z,\,zs(z)\bigr)$; here we use the Pascal array for the Narayana decomposition.

\subsection{RNA secondary structures}\label{subsec:rna}

\begin{definition}\label{def:structure}
Let $\ell\geq 1$. An \emph{RNA secondary structure with minimum hairpin length $\ell$} of length $n$ is a word of length $n$ over the alphabet $\{N,E,S\}$ such that the following conditions hold.
\begin{enumerate}
\renewcommand{\labelenumi}{(\alph{enumi})}
\item The subword formed by the letters $N$ and $S$ is a Dyck word, so the letters $N$ and $S$ are matched in the usual noncrossing way.
\item Every matched pair $N\cdots S$ that encloses no other matched pair encloses at least $\ell$ letters $E$.
\end{enumerate}
The letter $N$ opens a base pair, $S$ closes it, and $E$ is an unpaired base. A \emph{canonical} structure is a structure with $\ell=1$.
\end{definition}

Every matched pair is either a hairpin or encloses a hairpin. Hence condition (b) is equivalent to requiring at least $\ell$ unpaired bases inside every matched pair. In positional notation, a pair with endpoints $i<j$ therefore satisfies $j-i>\ell$. For $\ell=1$, condition (b) says that the factor $NS$ never occurs. A \emph{hairpin} of a structure is a matched pair that encloses no other matched pair. Let $r_n$ denote the number of canonical structures of length $n$, and let $s(z)=\sum_{n\geq 0}r_nz^n$.

A nonempty canonical structure either ends with $E$ or has the form $\sigma N\tau S$, where $\sigma$ is a canonical structure and $\tau$ is a nonempty canonical structure. Hence
\begin{equation}\label{eq:fe}
s(z)=1+zs(z)+z^2s(z)\bigl(s(z)-1\bigr).
\end{equation}
Equation \eqref{eq:fe} is equivalent to $(1-z+z^2)s(z)=1+z^2s(z)^2$, whose solution with $s(0)=1$ is
\begin{equation*}
s(z)=\frac{1-z+z^2-\sqrt{1-2z-z^2-2z^3+z^4}}{2z^2}.
\end{equation*}
We also use the rearrangement
\begin{equation}\label{eq:key}
s(z)-1-zs(z)=z^2s(z)\bigl(s(z)-1\bigr).
\end{equation}

\begin{remark}\label{rem:motzkin}
The equation $m(z)=1+zm(z)+z^2m(z)^2$ defines the Motzkin numbers \seqnum{A001006}, which begin $1,1,2,4,9,21,\ldots$. In contrast to \eqref{eq:fe}, the Motzkin equation permits an empty interior in the final matched pair. This is precisely the configuration excluded by the minimum hairpin length condition when $\ell=1$.
\end{remark}

\section{Dyck skeletons and the Narayana decomposition}\label{sec:skeleton}

\subsection{Skeletons}\label{subsec:skeletons}

\begin{figure}[htbp]
\centering
\begin{tikzpicture}[x=.57cm,y=.57cm,font=\small]
\node[anchor=west] at (0,3.65) {$p=1$};
\node[anchor=east] at (15,3.65) {$N(3,1)=1$};
\begin{scope}[shift={(4.5,0)}]
\draw[rna baseline] (0,0)--(6,0);
\draw[rna path] (0,0)--(1,1)--(2,2)--(3,3)--(4,2)--(5,1)--(6,0);
\node[rna peak] at (3,3) {};
\node[below=2pt] at (3,0) {$NNNSSS$};
\end{scope}
\node[anchor=west] at (0,-1.25) {$p=2$};
\node[anchor=east] at (15,-1.25) {$N(3,2)=3$};
\begin{scope}[shift={(0,-4.25)},xscale=.76]
\draw[rna baseline] (0,0)--(6,0);
\draw[rna path] (0,0)--(1,1)--(2,2)--(3,1)--(4,2)--(5,1)--(6,0);
\node[rna peak] at (2,2) {};
\node[rna peak] at (4,2) {};
\node[below=2pt] at (3,0) {$NNSNSS$};
\end{scope}
\begin{scope}[shift={(5.2,-4.25)},xscale=.76]
\draw[rna baseline] (0,0)--(6,0);
\draw[rna path] (0,0)--(1,1)--(2,2)--(3,1)--(4,0)--(5,1)--(6,0);
\node[rna peak] at (2,2) {};
\node[rna peak] at (5,1) {};
\node[below=2pt] at (3,0) {$NNSSNS$};
\end{scope}
\begin{scope}[shift={(10.4,-4.25)},xscale=.76]
\draw[rna baseline] (0,0)--(6,0);
\draw[rna path] (0,0)--(1,1)--(2,0)--(3,1)--(4,2)--(5,1)--(6,0);
\node[rna peak] at (1,1) {};
\node[rna peak] at (4,2) {};
\node[below=2pt] at (3,0) {$NSNNSS$};
\end{scope}
\node[anchor=west] at (0,-6.05) {$p=3$};
\node[anchor=east] at (15,-6.05) {$N(3,3)=1$};
\begin{scope}[shift={(4.5,-8.2)}]
\draw[rna baseline] (0,0)--(6,0);
\draw[rna path] (0,0)--(1,1)--(2,0)--(3,1)--(4,0)--(5,1)--(6,0);
\node[rna peak] at (1,1) {};
\node[rna peak] at (3,1) {};
\node[rna peak] at (5,1) {};
\node[below=2pt] at (3,0) {$NSNSNS$};
\end{scope}
\node[rna note] at (7.5,-9.6) {$C_3=N(3,1)+N(3,2)+N(3,3)=1+3+1=5$.};
\end{tikzpicture}
\caption{The five Dyck paths of semilength $3$, grouped by the number of peaks $p$. Open circles mark the peaks.}
\label{fig:rna-skeletons}
\end{figure}
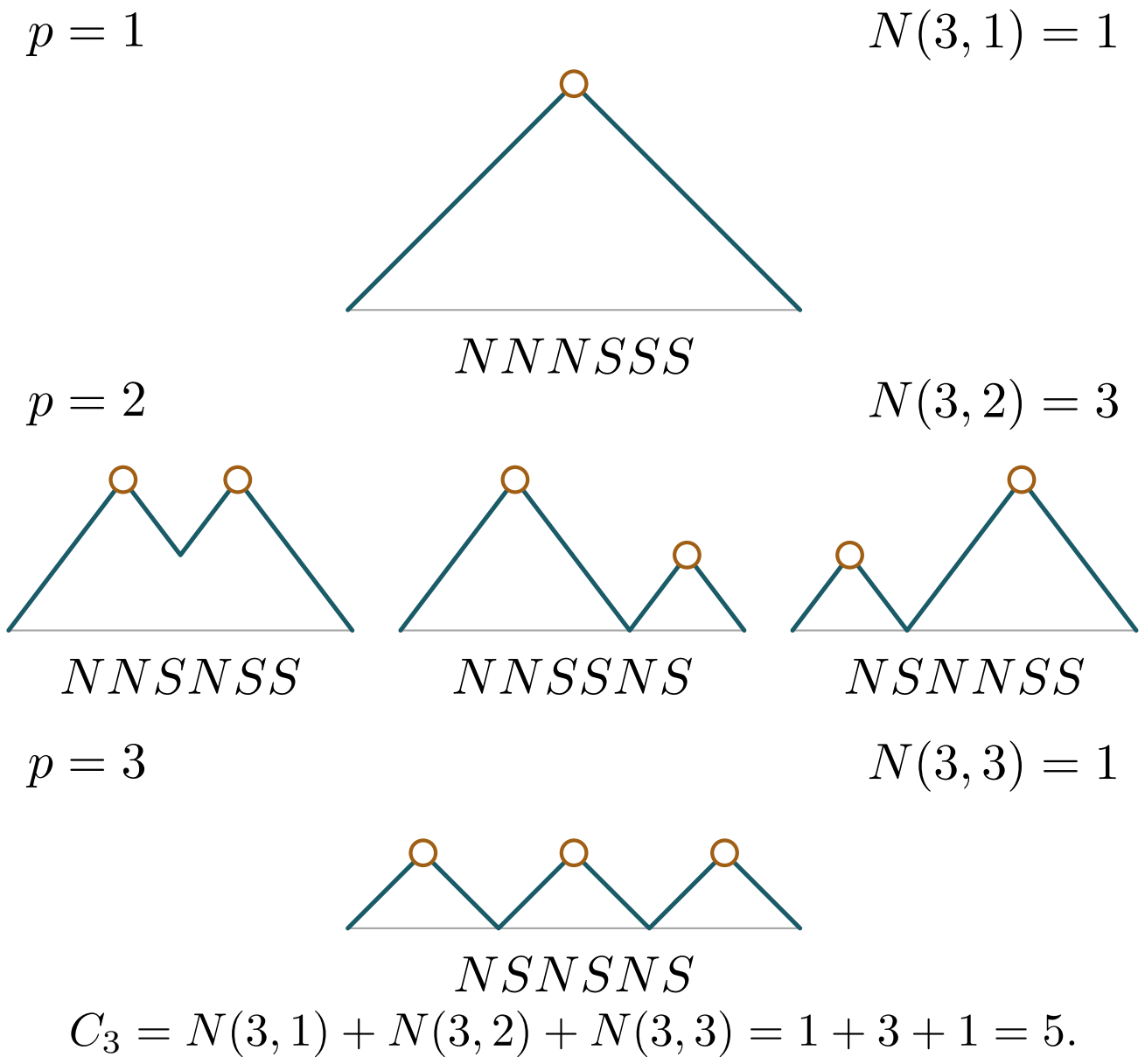

A \emph{Dyck path} of semilength $m$ is a word with $m$ letters $N$ and $m$ letters $S$ in which no prefix contains more letters $S$ than letters $N$. The Dyck paths of semilength $m$ are counted by the Catalan number $C_m$, sequence \seqnum{A000108}. A \emph{peak} of a Dyck path is an occurrence of the factor $NS$. For a Dyck path $D$, let $m(D)$ denote its semilength and $p(D)$ its number of peaks. The Narayana number $N(m,p)$ counts the Dyck paths of semilength $m$ with $p$ peaks, so that
\begin{equation*}
\begin{aligned}
N(0,0)&=1,\qquad N(0,p)=0\quad(p>0),\\
N(m,p)&=\frac{1}{m}\binom{m}{p}\binom{m}{p-1}\quad\text{for }m\geq 1.
\end{aligned}
\end{equation*}
For example, the five Dyck paths of semilength $3$ are $NNNSSS$, $NNSNSS$, $NNSSNS$, $NSNNSS$, and $NSNSNS$, with $1$, $2$, $2$, $2$, and $3$ peaks, respectively. Figure~\ref{fig:rna-skeletons} groups them by number of peaks.

Deleting every letter $E$ from a structure leaves a Dyck path, which we call the \emph{skeleton} of the structure. For a Dyck path $D$ and integers $n\geq 0$ and $\ell\geq 1$, let $I_\ell(D;n)$ denote the set of structures with minimum hairpin length $\ell$ of length $n$ whose skeleton is $D$, and write $I(D;n)=I_1(D;n)$. Every structure has exactly one skeleton, so the sets $I_\ell(D;n)$ partition the structures of length $n$.

\subsection{Counting insertions}\label{subsec:insertions}

A Dyck path $D$ of semilength $m$ has $2m+1$ gaps: one before the first letter, one after the last letter, and one between each pair of consecutive letters. For the empty path there is a single gap. A structure with skeleton $D$ is determined by the numbers $x_0,x_1,\ldots,x_{2m}\geq 0$ of letters $E$ placed in these gaps, and it has length $n$ precisely when
\begin{equation}\label{eq:gaps}
x_0+x_1+\cdots+x_{2m}=n-2m.
\end{equation}

\begin{figure}[htbp]
\centering
\begin{tikzpicture}[x=.64cm,y=.64cm,font=\small]
\node[anchor=west,font=\small\bfseries] at (0,3.15) {(a) Fixed skeleton};
\draw[rna baseline] (4.5,0)--(8.5,0);
\draw[rna path] (4.5,0)--(5.5,1)--(6.5,2)--(7.5,1)--(8.5,0);
\node[rna peak] at (6.5,2) {};
\node[right=3pt] at (6.5,2) {peak};
\node[rna note] at (6.5,-.55) {$D=NNSS$, $m=2$, $p=1$};
\draw[rna arrow] (6.5,-.95)--(6.5,-1.5);
\node[anchor=west,font=\small\bfseries] at (0,-1.8) {(b) Five insertion gaps};
\foreach \j in {0,1,2,3,4}{
  \ifnum\j=2
    \node[rna peakgap] at ({1+2.75*\j},-2.7) {$x_\j$};
    \node[rna note,text=RNApeak] at ({1+2.75*\j},-3.35) {$\geq\ell$};
  \else
    \node[rna gap] at ({1+2.75*\j},-2.7) {$x_\j$};
    \node[rna note] at ({1+2.75*\j},-3.35) {$\geq0$};
  \fi
}
\foreach \j/\letter in {0/N,1/N,2/S,3/S}
  \node[text=RNApair] at ({2.375+2.75*\j},-2.7) {$\letter$};
\node[rna note] at (6.5,-4.1) {$x_0+x_1+x_2+x_3+x_4=n-4$};
\draw[rna arrow] (6.5,-4.48)--(6.5,-5.02);
\node[anchor=west,font=\small\bfseries] at (0,-5.35) {(c) One valid structure for $\ell=2$};
\begin{scope}[shift={(2.5,-8.8)}]
  \draw[rna baseline] (0,0)--(8,0);
  \draw[rna optional] (0,0)--(1,0);
  \draw[rna path] (1,0)--(2,1)--(3,2);
  \draw[rna required] (3,2)--(4,2)--(5,2);
  \draw[rna path] (5,2)--(6,1)--(7,0);
  \draw[rna optional] (7,0)--(8,0);
  \node[rna note,text=RNApeak] at (4,2.4) {mandatory $E$'s};
  \foreach \i/\letter in {0/E,1/N,2/N,3/E,4/E,5/S,6/S,7/E}
    \node[below=1pt] at ({\i+.5},0) {$\letter$};
\end{scope}
\node[rna note] at (6.5,-9.9) {$(x_0,\ldots,x_4)=(1,0,2,0,1)$, $n=8$};
\node[rna note] at (6.5,-10.55) {$ENNEESSE\in I_2(NNSS;8)$};
\end{tikzpicture}
\caption{The insertion construction for $D=NNSS$. Each interior peak gap must receive at least $\ell$ unpaired bases; all other gaps may be empty. In (c), solid thick horizontal steps are the two mandatory bases, and dashed horizontal steps are optional bases.}
\label{fig:rna-insertions}
\end{figure}
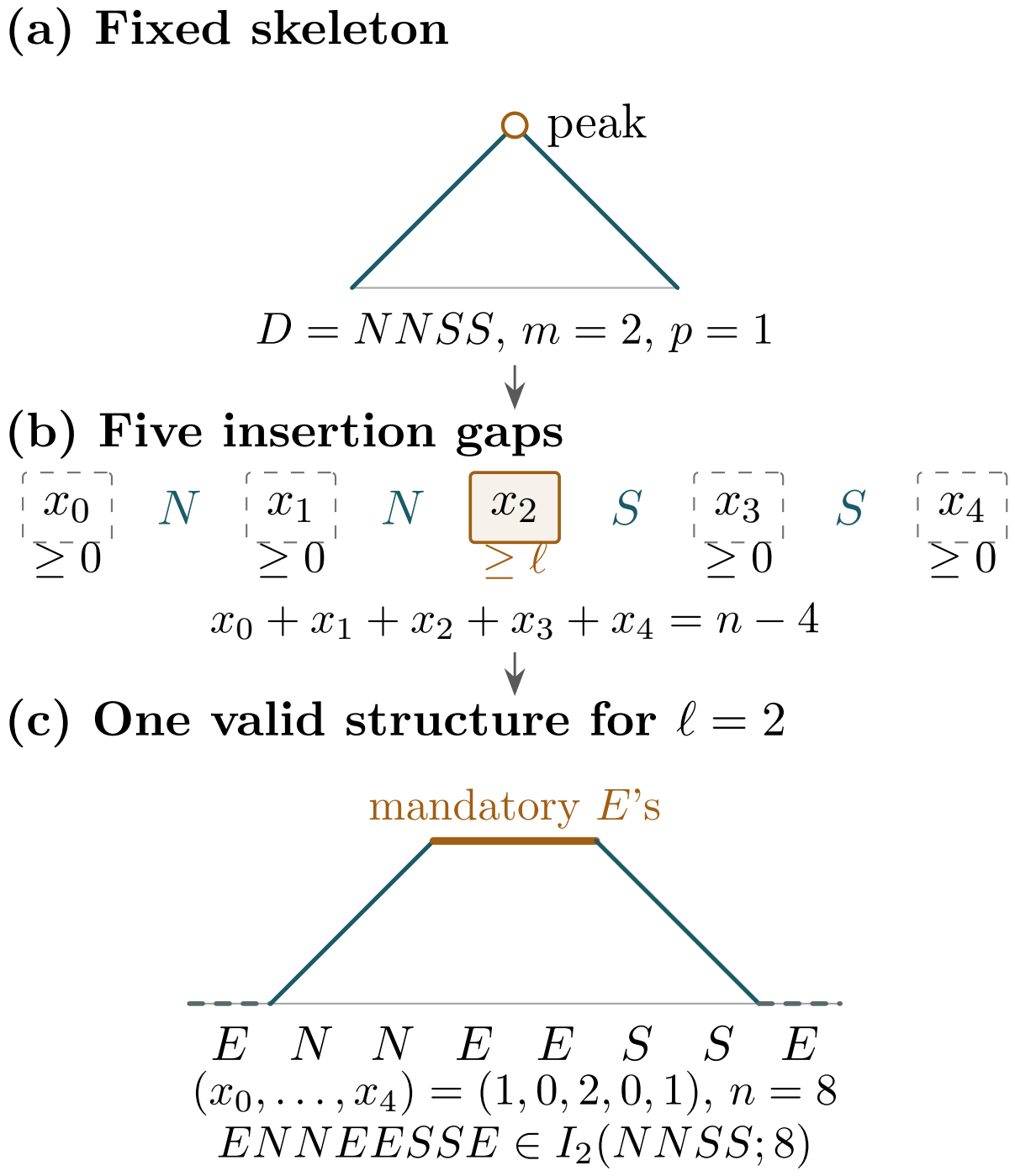

Figure~\ref{fig:rna-insertions} shows the gaps of $D=NNSS$ and one insertion with minimum hairpin length $2$.

\begin{lemma}\label{lem:peaks}
Let $D$ be a Dyck path and let $\ell\geq 1$. The word obtained by placing $x_i$ letters $E$ in the gap $i$ of $D$ for each $i$ is a structure with minimum hairpin length $\ell$ if and only if $x_i\geq \ell$ for every gap $i$ that lies inside a peak of $D$.
\end{lemma}

\begin{proof}
Condition (a) of Definition~\ref{def:structure} holds because inserting letters $E$ does not change the subword of letters $N$ and $S$. A matched pair that encloses no other matched pair consists of two adjacent letters of $D$, so it is a peak, and the letters it encloses are exactly the $x_i$ letters $E$ placed in its interior gap. Hence condition (b) holds if and only if $x_i\geq \ell$ for every such gap.
\end{proof}

Choi \cite[Prop.\ 2.1]{Choi2019} used the same principle, with at most one unpaired symbol in each gap, to count island diagrams.

\begin{theorem}\label{thm:insertion}
Let $D$ be a Dyck path with $m$ pairs and $p$ peaks, and let $\ell\geq 1$. Then
\begin{equation*}
|I_\ell(D;n)|=\binom{n-\ell p}{2m}.
\end{equation*}
\end{theorem}

\begin{proof}
Distinct peaks have distinct interior gaps. By Lemma~\ref{lem:peaks} we count the solutions of \eqref{eq:gaps} in $2m+1$ nonnegative integers in which the $p$ peak variables are at least $\ell$. Subtracting $\ell$ from each peak variable gives a bijection with the nonnegative solutions of a sum of $2m+1$ variables equal to $n-2m-\ell p$. If this number is negative, there are no solutions. Otherwise, by stars and bars, there are
\begin{equation*}
\binom{(n-2m-\ell p)+2m}{2m}=\binom{n-\ell p}{2m}
\end{equation*}
such solutions, where the binomial coefficient is zero when $n-\ell p<2m$.
\end{proof}

For canonical structures, Theorem~\ref{thm:insertion} gives $|I(D;n)|=\binom{n-p}{2m}$.

\begin{example}\label{ex:ns}
For $D=NS$ we have $m=p=1$, so $|I(NS;n)|=\binom{n-1}{2}$. The structures with skeleton $NS$ have the form $E^aNE^bSE^c$ with $a,c\geq 0$, $b\geq 1$, and $a+b+c=n-2$. For $n=4$ these are $NEES$, $NESE$, and $ENES$. For $n=5$ these are $NEEES$, $NEESE$, $NESEE$, $ENEES$, $ENESE$, and $EENES$.
\end{example}

\begin{example}\label{ex:n6}
Table~\ref{tab:n6} lists the contributions of the skeletons to $r_6=17$. Skeletons with $m=3$ contribute $\binom{6-p}{6}=0$.
\end{example}

\begin{table}[H]
\begin{center}
\begin{tabular}{|l|c|c|c|}
\hline
Skeleton $D$ & $m$ & $p$ & $\binom{6-p}{2m}$\\
\hline
empty path & $0$ & $0$ & $1$\\
$NS$ & $1$ & $1$ & $10$\\
$NNSS$ & $2$ & $1$ & $5$\\
$NSNS$ & $2$ & $2$ & $1$\\
\hline
total & & & $17$\\
\hline
\end{tabular}
\end{center}
\caption{Contributions of the Dyck skeletons to the canonical structures of length $6$.}
\label{tab:n6}
\end{table}

\subsection{Counting by base pairs and hairpins}\label{subsec:hairpins}

For $n,h,k\geq 0$ and $\ell\geq 1$, let $A_\ell(n,h,k)$ denote the number of structures with minimum hairpin length $\ell$ of length $n$ with $h$ hairpins and $k$ base pairs, and write $A(n,h,k)=A_1(n,h,k)$.

\begin{theorem}\label{thm:hairpins}
For all $n,h,k\geq 0$ and $\ell\geq 1$,
\begin{equation*}
A_\ell(n,h,k)=N(k,h)\binom{n-\ell h}{2k}.
\end{equation*}
Equivalently,
\begin{equation}\label{eq:trivariate}
\sum_{n,h,k\geq 0}A_\ell(n,h,k)\,z^n y^h x^k=\frac{1}{1-z}\,\Nar\Bigl(\frac{xz^2}{(1-z)^2},\,yz^\ell\Bigr).
\end{equation}
\end{theorem}

\begin{proof}
A structure with $k$ base pairs and $h$ hairpins has a skeleton of semilength $k$ with $h$ peaks. There are $N(k,h)$ such skeletons, and by Theorem~\ref{thm:insertion} each one is the skeleton of exactly $\binom{n-\ell h}{2k}$ structures of length $n$. The generating function follows from $\sum_{n\geq 0}\binom{n-\ell h}{2k}z^n=z^{\ell h}z^{2k}/(1-z)^{2k+1}$.
\end{proof}

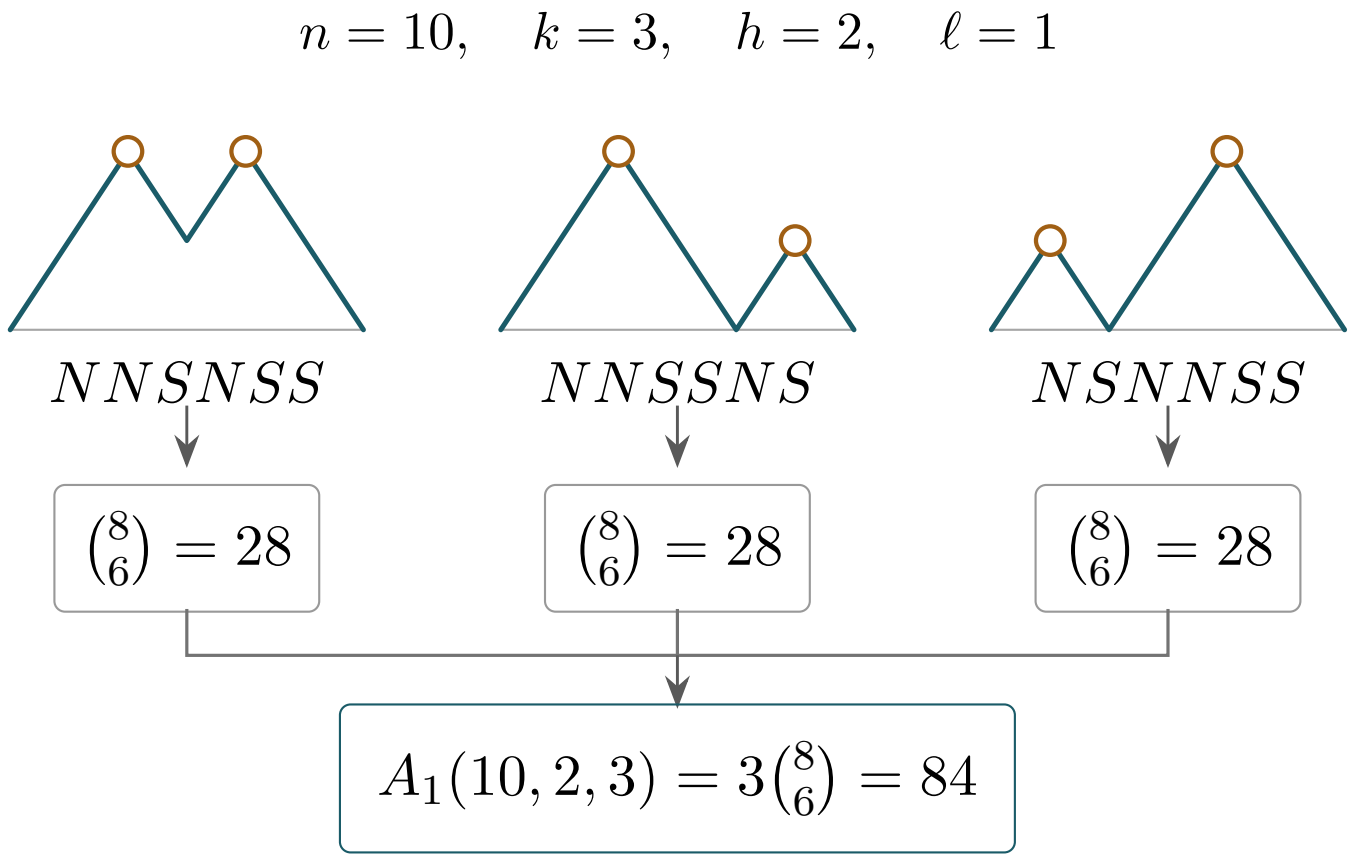
\begin{figure}[htbp]
\centering
\begin{tikzpicture}[font=\small,x=.59cm,y=.59cm]
\node[rna note] at (7.5,3.3) {$n=10,\quad k=3,\quad h=2,\quad\ell=1$};
\begin{scope}[shift={(0,0)},xscale=.66]
\draw[rna baseline] (0,0)--(6,0);
\draw[rna path] (0,0)--(1,1)--(2,2)--(3,1)--(4,2)--(5,1)--(6,0);
\node[rna peak] at (2,2) {};
\node[rna peak] at (4,2) {};
\node[below=2pt] at (3,0) {$NNSNSS$};
\draw[rna arrow] (3,-.85)--(3,-1.55);
\node[draw=black!40,rounded corners=2pt,inner sep=5pt] at (3,-2.45) {$\binom{8}{6}=28$};
\end{scope}
\begin{scope}[shift={(5.5,0)},xscale=.66]
\draw[rna baseline] (0,0)--(6,0);
\draw[rna path] (0,0)--(1,1)--(2,2)--(3,1)--(4,0)--(5,1)--(6,0);
\node[rna peak] at (2,2) {};
\node[rna peak] at (5,1) {};
\node[below=2pt] at (3,0) {$NNSSNS$};
\draw[rna arrow] (3,-.85)--(3,-1.55);
\node[draw=black!40,rounded corners=2pt,inner sep=5pt] at (3,-2.45) {$\binom{8}{6}=28$};
\end{scope}
\begin{scope}[shift={(11,0)},xscale=.66]
\draw[rna baseline] (0,0)--(6,0);
\draw[rna path] (0,0)--(1,1)--(2,0)--(3,1)--(4,2)--(5,1)--(6,0);
\node[rna peak] at (1,1) {};
\node[rna peak] at (4,2) {};
\node[below=2pt] at (3,0) {$NSNNSS$};
\draw[rna arrow] (3,-.85)--(3,-1.55);
\node[draw=black!40,rounded corners=2pt,inner sep=5pt] at (3,-2.45) {$\binom{8}{6}=28$};
\end{scope}
\draw[black!55,line width=.6pt] (1.98,-3.13)--(1.98,-3.65)--(12.98,-3.65)--(12.98,-3.13);
\draw[black!55,line width=.6pt] (7.48,-3.13)--(7.48,-3.65);
\draw[rna arrow] (7.48,-3.65)--(7.48,-4.25);
\node[draw=RNApair,rounded corners=2pt,inner sep=7pt,align=center] at (7.48,-5.03) {$A_1(10,2,3)=3\binom{8}{6}=84$};
\end{tikzpicture}
\caption{Joint enumeration with three base pairs and two hairpins. Each of the $N(3,2)=3$ distinct skeletons has seven insertion gaps and yields $\binom{10-2}{6}=28$ canonical structures. The three classes are disjoint.}
\label{fig:rna-joint}
\end{figure}

Figure~\ref{fig:rna-joint} illustrates Theorem~\ref{thm:hairpins} for $(n,h,k,\ell)=(10,2,3,1)$.

\begin{remark}\label{rem:bkz}
Bu, Kauers, and Zeilberger \cite[Thm.\ 2]{BuKauersZeilberger2026} give an algebraic generating function $F_{\mathrm{BKZ}}(z;y,x)$ for the joint hairpin and base-pair statistics. Their displayed function omits the empty structure and the single unpaired base. In the canonical case $\ell=1$, our generating function in \eqref{eq:trivariate} therefore satisfies the exact identity
\[
F_{\mathrm{BKZ}}(z;y,x)=\frac{1}{1-z}\Nar\!\left(\frac{xz^2}{(1-z)^2},yz\right)-1-z.
\]
Indeed, substituting $U=(1-z)(F_{\mathrm{BKZ}}+1+z)$ into the Narayana equation $U=1+qU(U-1+t)$, with $q=xz^2/(1-z)^2$ and $t=yz$, gives the quadratic equation underlying their Theorem~2, including its discriminant. Thus the two generating functions agree in all coefficients for $n\geq 2$. This comparison applies to the canonical model $\ell=1$.
\end{remark}

\begin{corollary}\label{cor:sw}
For $n\geq 1$ and $0\leq k<n$,
\begin{equation*}
\sum_{h\geq 0}N(k,h)\binom{n-h}{2k}=\frac{1}{n-k}\binom{n-k}{k}\binom{n-k}{k+1}.
\end{equation*}
\end{corollary}

\begin{proof}
By Theorem~\ref{thm:hairpins}, the left side is the number of canonical structures of length $n$ with $k$ base pairs. Schmitt and Waterman \cite{SchmittWaterman1994} showed that this number equals the right side.
\end{proof}

\subsection{The Narayana decomposition}\label{subsec:narayana}

Let $\Nar(x,t)=\sum_{m,p\geq 0}N(m,p)x^mt^p$ be the bivariate Narayana generating function, and let $\nu_m(t)=\sum_{p\geq 0}N(m,p)t^p$ be the Narayana polynomials.

\begin{theorem}\label{thm:narayana}
For every $n\geq 0$,
\begin{equation}\label{eq:narsum}
r_n=\sum_{m\geq 0}\sum_{p\geq 0}N(m,p)\binom{n-p}{2m}=\sum_{m\geq 0}\sum_{p\geq 0}N(m,p)\,P_{n-p,\,2m}.
\end{equation}
Equivalently,
\begin{equation}\label{eq:nargf}
(1-z)\,s(z)=\Nar\Bigl(\frac{z^2}{(1-z)^2},\,z\Bigr),
\qquad
s(z)=\sum_{m\geq 0}\nu_m(z)\,\frac{z^{2m}}{(1-z)^{2m+1}}.
\end{equation}
\end{theorem}

\begin{proof}
Summing Theorem~\ref{thm:insertion} over all skeletons and grouping the skeletons by $m$ and $p$ gives \eqref{eq:narsum}. Since $\sum_{n\geq 0}\binom{n-p}{2m}z^n=z^p\,z^{2m}/(1-z)^{2m+1}$, the identity \eqref{eq:narsum} is equivalent to \eqref{eq:nargf}.

\begin{figure}[htbp]
\centering
\begin{tikzpicture}[x=.58cm,y=.58cm,font=\small]
\node[anchor=west,font=\small\bfseries] at (0,3.8) {(a) $D_1\ne\emptyset$};
\draw[rna baseline] (0,0)--(10,0);
\draw[rna required] (0,0)--(1,1);
\draw[rna path] (1,1)--(2,2)--(3,1)--(4,2)--(5,1);
\draw[rna required] (5,1)--(6,0);
\draw[rna path,dashed] (6,0)--(7,1)--(8,2)--(9,1)--(10,0);
\node[rna peak] at (2,2) {};
\node[rna peak] at (4,2) {};
\node[rna peak] at (8,2) {};
\draw[RNApair!70,dashed,rounded corners] (.8,.75) rectangle (5.2,2.35);
\draw[RNAfree,dashed,rounded corners] (5.85,-.18) rectangle (10.15,2.35);
\node[above] at (3,2.35) {$D_1$};
\node[above] at (8,2.35) {$D_2$};
\node[RNApeak,left] at (.5,.5) {$N$};
\node[RNApeak,right] at (5.5,.7) {$S$};
\fill (6,0) circle (1.5pt);
\node[rna note,below=3pt] at (6,0) {first return};
\node[rna note,anchor=west] at (11,1.5) {$q(\mathcal N-1)\mathcal N$};
\node[rna note,anchor=west] at (11,.55) {no new peak};
\begin{scope}[shift={(0,-5.25)}]
\node[anchor=west,font=\small\bfseries] at (0,3.65) {(b) $D_1=\emptyset$};
\draw[rna baseline] (0,0)--(6,0);
\draw[rna required] (0,0)--(1,1)--(2,0);
\node[rna peak] at (1,1) {};
\draw[rna path,dashed] (2,0)--(3,1)--(4,2)--(5,1)--(6,0);
\node[rna peak] at (4,2) {};
\draw[RNAfree,dashed,rounded corners] (1.85,-.18) rectangle (6.15,2.35);
\node[above] at (4,2.35) {$D_2$};
\node[RNApeak,left] at (.35,.45) {$N$};
\node[RNApeak,right] at (1.7,.55) {$S$};
\fill (2,0) circle (1.5pt);
\node[rna note,below=3pt] at (2,0) {first return};
\node[rna note,anchor=west] at (11,1.5) {$qt\mathcal N$};
\node[rna note,anchor=west] at (11,.55) {one new peak};
\end{scope}
\node[rna note] at (7.1,-7.25) {$\mathcal N=1+q(\mathcal N-1)\mathcal N+qt\mathcal N
=1+q\mathcal N(\mathcal N-1+t)$.};
\end{tikzpicture}
\caption{First-return decomposition $D=ND_1SD_2$ of a nonempty Dyck path. If $D_1$ is nonempty, the outer pair adds one to the semilength but no peak. If $D_1$ is empty, it contributes a new peak, marked by $t$. The empty path contributes $1$.}
\label{fig:rna-first-return}
\end{figure}
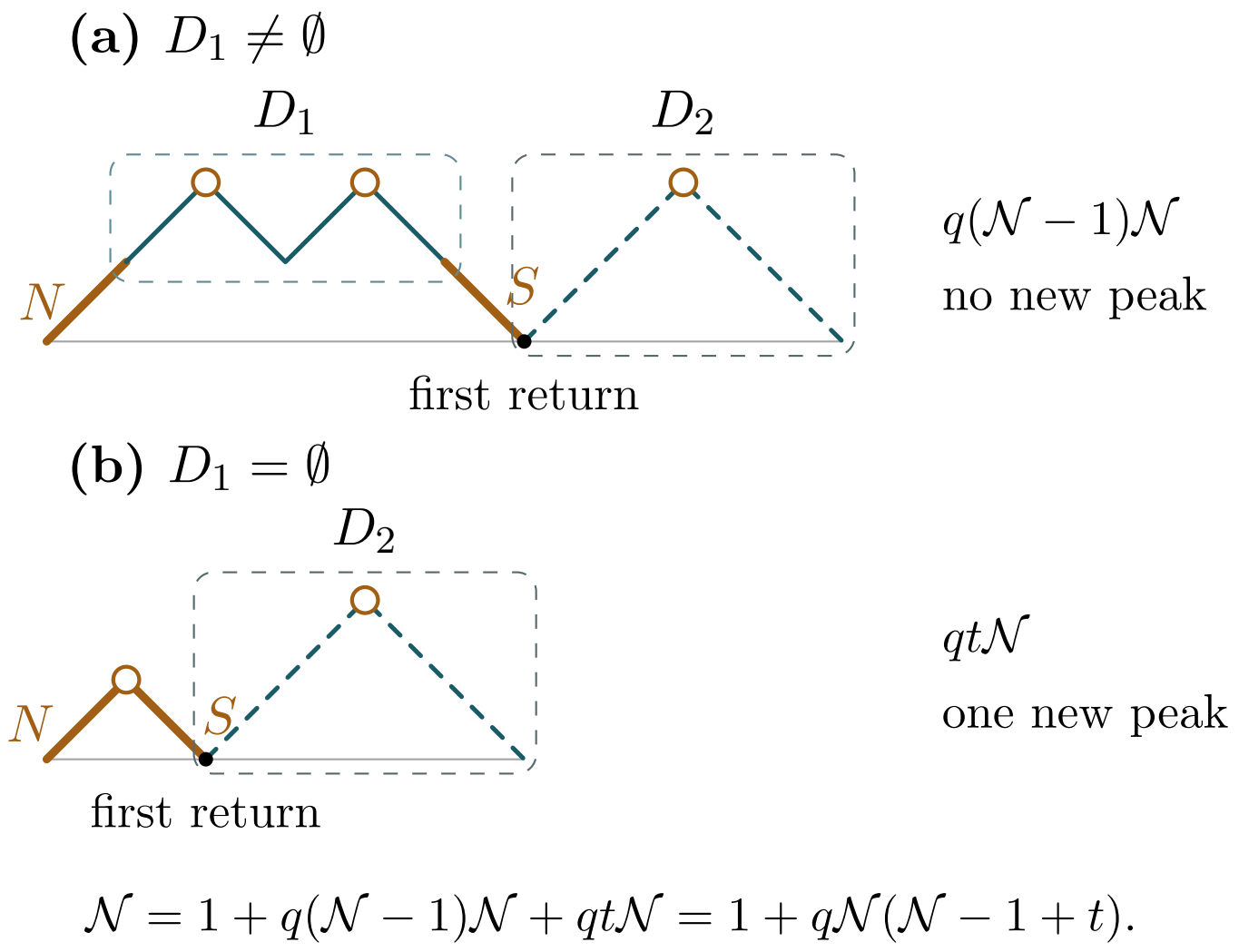

We also derive \eqref{eq:nargf} directly from the functional equations. A nonempty Dyck path factors uniquely as $ND_1SD_2$ with Dyck paths $D_1$ and $D_2$, and the factor $ND_1S$ contributes the peaks of $D_1$ when $D_1$ is nonempty and one peak when $D_1$ is empty; see Figure~\ref{fig:rna-first-return}. Hence
\begin{equation*}
\Nar=1+x\,\Nar\,(\Nar-1+t).
\end{equation*}
Let $u(z)=(1-z)s(z)$. Equation \eqref{eq:fe} is equivalent to $(1-z)s=1+z^2s(s-1)$, and substituting $s=u/(1-z)$ gives
\begin{equation*}
u=1+\frac{z^2}{(1-z)^2}\,u\,(u-1+z).
\end{equation*}
This equation is the Narayana equation with $x=z^2/(1-z)^2$ and $t=z$. Since $z^2/(1-z)^2$ has zero constant term, the equation recursively determines a unique formal power series with constant term $1$. Hence $u(z)=\Nar\bigl(z^2/(1-z)^2,z\bigr)$.
\end{proof}

In the second form of \eqref{eq:nargf}, the Pascal column $z^{2m}/(1-z)^{2m+1}$ distributes the unpaired bases among the $2m+1$ gaps of a skeleton with $m$ pairs, and the factor $z^p$ in $\nu_m(z)$ places the one required unpaired base in each of the $p$ hairpin loops.

\begin{theorem}\label{thm:ell}
Let $r_n^{(\ell)}$ denote the number of structures of length $n$ with minimum hairpin length $\ell$, and let $s_\ell(z)=\sum_{n\geq 0}r_n^{(\ell)}z^n$. Then
\begin{equation*}
r_n^{(\ell)}=\sum_{m\geq 0}\sum_{p\geq 0}N(m,p)\binom{n-\ell p}{2m},
\qquad
(1-z)\,s_\ell(z)=\Nar\Bigl(\frac{z^2}{(1-z)^2},\,z^\ell\Bigr).
\end{equation*}
\end{theorem}

\begin{proof}
Sum Theorem~\ref{thm:hairpins} over $h$ and $k$, or set $x=y=1$ in \eqref{eq:trivariate}.
\end{proof}

Table~\ref{tab:ell} lists the first values for $\ell\leq 3$. The rows for $\ell=1$, $2$, and $3$ agree with \seqnum{A004148}, \seqnum{A004149}, and \seqnum{A023421}, respectively. For $\ell=3$, the generating function satisfies $z^2s_3(z)^2-(1-z+z^2+z^3+z^4)s_3(z)+1=0$, which is the defining equation of \seqnum{A023421}. The triangles $A_\ell(n,h)=\sum_{k}A_\ell(n,h,k)$ of structures counted by length and number of hairpins are \seqnum{A089741} for $\ell=1$, \seqnum{A404143} for $\ell=2$, and \seqnum{A404144} for $\ell=3$. Setting $x=1$ in \eqref{eq:trivariate} gives the generating function of these triangles in the uniform form
\begin{equation}\label{eq:hairpingf}
\sum_{n,h\geq 0}A_\ell(n,h)z^ny^h=\frac{1-2z+2z^2-yz^{\ell+2}-\sqrt{(1-yz^{\ell+2})(1-4z+4z^2-yz^{\ell+2})}}{2z^2(1-z)},
\end{equation}
which for $\ell=1$ agrees with the generating function recorded in \seqnum{A089741}. We checked Theorems~\ref{thm:insertion}, \ref{thm:hairpins}, \ref{thm:narayana}, and \ref{thm:ell} for $\ell\leq 3$ and $n\leq 11$ by listing all words over $\{N,E,S\}$ of length $n$.

\begin{table}[H]
\begin{center}
\begin{tabular}{|c|cccccccccccc|}
\hline
$n$ & $0$ & $1$ & $2$ & $3$ & $4$ & $5$ & $6$ & $7$ & $8$ & $9$ & $10$ & $11$\\
\hline
$\ell=1$ & $1$ & $1$ & $1$ & $2$ & $4$ & $8$ & $17$ & $37$ & $82$ & $185$ & $423$ & $978$\\
$\ell=2$ & $1$ & $1$ & $1$ & $1$ & $2$ & $4$ & $8$ & $16$ & $33$ & $69$ & $146$ & $312$\\
$\ell=3$ & $1$ & $1$ & $1$ & $1$ & $1$ & $2$ & $4$ & $8$ & $16$ & $32$ & $65$ & $133$\\
\hline
\end{tabular}
\end{center}
\caption{The numbers $r_n^{(\ell)}$ of structures with minimum hairpin length $\ell$.}
\label{tab:ell}
\end{table}

\subsection{Column shifts and Catalan leading coefficients}
\label{subsec:shifts}

From Theorem~\ref{thm:hairpins}, we have
\[
A_\ell(n,h)=\sum_{k\geq 0}N(k,h)\binom{n-\ell h}{2k}.
\]
We observe that, for fixed $h$, the dependence on $n$ and $\ell$ is only through $n-\ell h$. We therefore put
\begin{equation}\label{eq:B}
B(s,h)=\sum_{k\geq 0}N(k,h)\binom{2h+s}{2k},
\end{equation}
for $s,h\geq 0$. Here $s$ is the excess length above the minimum possible length $(\ell+2)h$ for a structure with $h$ hairpins.

\begin{corollary}\label{cor:shift}
Let $\ell\geq 1$ and $h\geq 0$. Then
\begin{equation*}
A_\ell(n,h)=B\bigl(n-(\ell+2)h,\,h\bigr)
\quad\text{for } n\geq(\ell+2)h,
\end{equation*}
and $A_\ell(n,h)=0$ for $0\leq n<(\ell+2)h$.
Consequently,
\[
A_{\ell+d}(n,h)=A_\ell(n-dh,h)
\]
for all $d\geq 0$ and $n\geq dh$.
\end{corollary}

\begin{proof}
Let $n=(\ell+2)h+s$, where $s\geq 0$. 
Then $n-\ell h=2h+s$, and the result follows
from \eqref{eq:B}. 

For $n-\ell h<2h$, the terms with $k\geq h$
vanish since $n-\ell h<2k$, while those with
$k<h$ vanish since $N(k,h)=0$.
The last identity follows from
\[
n-(\ell+d)h=(n-dh)-\ell h.
\]

To see this combinatorially, insert $d$ letters $E$
into each of the $h$ hairpin loops of a structure
of length $n-dh$ with minimum hairpin length $\ell$.
The resulting structure has length $n$ and minimum
hairpin length $\ell+d$. Conversely, deleting
$d$ letters $E$ from each hairpin loop recovers
the original structure.
\end{proof}

Hence, column $h$ of \seqnum{A404144} is obtained
by shifting column $h$ of \seqnum{A404143} down
by $h$ rows.

The column-shift identity is also implicit in the generating functions of Hofacker, Schuster, and Stadler [7] for structures with a fixed number of hairpins.

\begin{remark}\label{rem:reindex}
For $\ell=1$, Corollary~\ref{cor:shift} gives
$B(s,h)=A_1(s+3h,h)$. Hence $B$ is a re-indexing
of \seqnum{A089741}. The columns $h=1$ and $h=2$ begin with $1,3,7,15,\ldots$ and $1,5,18,56,\ldots$, respectively. These agree with \seqnum{A000225} starting at index $1$ and \seqnum{A001793} starting at index $1$.
In \eqref{eq:hairpingf}, the column shift corresponds
to replacing $yz^3$ by $yz^{\ell+2}$.
\end{remark}

For fixed $s$, we consider $B(s,h)$ as a
polynomial in $h$. For a polynomial $q$ in $h$,
we use the notation
\[
\binom{q}{j}=\frac{q(q-1)\cdots(q-j+1)}{j!},\qquad \binom{q}{0}=1.
\]

\begin{theorem}\label{thm:catalan}
For every $s\geq 0$, $B(s,h)$ is a polynomial in $h$
given by
\begin{equation}\label{eq:poly}
B(s,h)=\sum_{j=0}^{\lfloor s/2\rfloor}
\frac{1}{j+1}
\binom{h+j-1}{j}
\binom{h+j}{j}
\binom{2h+s}{s-2j}.
\end{equation}
The polynomial has degree $s$ and leading
coefficient $C_{s+1}/s!$.
\end{theorem}

\begin{proof}
For $h\geq 1$, the terms in \eqref{eq:B} are
nonzero only when $k\geq h$. Setting $k=h+j$,
we have
\[
\binom{2h+s}{2h+2j}=\binom{2h+s}{s-2j}.
\]
From the definition of the Narayana numbers,
\begin{equation*}
N(h+j,h)
=\frac{1}{h+j}\binom{h+j}{j}\binom{h+j}{j+1}
=\frac{1}{j+1}
\binom{h+j-1}{j}\binom{h+j}{j}.
\end{equation*}
Substituting these expressions into \eqref{eq:B}
gives \eqref{eq:poly}. For $h=0$, both sides
equal $1$, since $\binom{j-1}{j}=0$ for $j\geq 1$.

Each term in \eqref{eq:poly} has degree
$j+j+(s-2j)=s$, with leading coefficient
\begin{equation*}
\frac{1}{j+1}\cdot\frac{1}{j!}
\cdot\frac{1}{j!}\cdot
\frac{2^{s-2j}}{(s-2j)!}
=\frac{1}{s!}\binom{s}{2j}2^{s-2j}C_j.
\end{equation*}
Since these coefficients are positive, the
polynomial has degree $s$. By Touchard's
identity \cite{Touchard1928,Shapiro1976},
\begin{equation*}
\sum_{j=0}^{\lfloor s/2\rfloor}
\binom{s}{2j}2^{s-2j}C_j=C_{s+1}.
\end{equation*}
It follows that the leading coefficient of
$B(s,h)$ is $C_{s+1}/s!$.
\end{proof}

Choi \cite{Choi2019} also uses Touchard's identity
in the study of RNA abstract shapes.

\begin{theorem}\label{thm:factors}
For every $s\geq 0$, the polynomial $B(s,h)$
is divisible in $\mathbb{Q}[h]$ by
$\prod_{i=1}^{\lfloor s/2\rfloor}(h+i)$.
If $s$ is odd, it is divisible by
$(2h+s)\prod_{i=1}^{\lfloor s/2\rfloor}(h+i)$.
\end{theorem}

\begin{proof}
Let $1\leq i\leq\lfloor s/2\rfloor$.
Evaluating \eqref{eq:poly} at $h=-i$, we
consider two cases.

If $j\geq i$, then
\[
\binom{h+j}{j}=\binom{j-i}{j}=0,
\]
since $0\leq j-i<j$. If $j<i$, then
\[
\binom{2h+s}{s-2j}=\binom{s-2i}{s-2j}=0,
\]
since $0\leq s-2i<s-2j$.
Thus every term vanishes, and $h+i$ is a
factor of $B(s,h)$.

For odd $s$, setting $h=-s/2$ gives
\[
\binom{2h+s}{s-2j}=\binom{0}{s-2j}=0
\]
for every $j\leq\lfloor s/2\rfloor$,
since $s-2j\geq 1$. Hence $2h+s$ is
also a factor of $B(s,h)$.

Since the linear factors are distinct up to
nonzero scalar multiples, their product
divides $B(s,h)$.
\end{proof}

Table~\ref{tab:B} gives the row polynomials and their first six values for $s\leq 5$. In particular, $B(2,h)$ is the $(h+1)$st heptagonal number, \seqnum{A000566}.

\begin{table}[H]
\begin{center}
\renewcommand{\arraystretch}{1.3}
\begin{tabular}{|c|l|l|}
\hline
$s$ & $B(s,h)$ & $h=0,1,2,3,4,5$\\
\hline
$0$ & $1$ & $1,1,1,1,1,1$\\
$1$ & $2h+1$ & $1,3,5,7,9,11$\\
$2$ & $\frac{1}{2}(h+1)(5h+2)$
& $1,7,18,34,55,81$\\
$3$ & $\frac{1}{6}(h+1)(2h+3)(7h+2)$
& $1,15,56,138,275,481$\\
$4$ & $\frac{1}{12}(h+1)(h+2)(21h^2+35h+6)$
& $1,31,160,500,1205,2471$\\
$5$ & $\frac{1}{20}(h+1)(h+2)(2h+5)(11h^2+17h+2)$
& $1,63,432,1672,4797,11403$\\
\hline
\end{tabular}
\end{center}
\caption{The row polynomials $B(s,h)$ for $s\leq 5$.}
\label{tab:B}
\end{table}

\begin{remark}\label{rem:sheffer}
We next ask whether the row polynomials form a Sheffer sequence. No rescaling $c_sB(s,h)$ with nonzero constants
$c_s$ forms a Sheffer sequence \cite{Roman1984},
and consequently none forms an Appell sequence.

Suppose otherwise. The monic polynomials
\[
\widehat{B}_s(h)=\frac{s!}{C_{s+1}}B(s,h)
\]
would satisfy
\[
Q\widehat{B}_s=s\widehat{B}_{s-1}
\]
for a single operator
\[
Q=\partial+a\partial^2+b\partial^3+\cdots,
\]
where $\partial=d/dh$.

The first three monic polynomials are
\begin{equation*}
\widehat{B}_1=h+\tfrac12,\qquad
\widehat{B}_2=h^2+\tfrac75h+\tfrac25,\qquad
\widehat{B}_3=h^3+\tfrac{39}{14}h^2+
\tfrac{31}{14}h+\tfrac37.
\end{equation*}
Comparing the constant terms in
$Q\widehat{B}_2=2\widehat{B}_1$
gives $a=-\frac15$. On the other hand,
comparing the coefficients of $h$ in
$Q\widehat{B}_3=3\widehat{B}_2$
gives $a=-\frac{8}{35}$,
which is a contradiction.
\end{remark}

The computed zeros of $B(s,h)$ suggest
the following conjecture.

\begin{conjecture}\label{conj:roots}
For every $s\geq 1$, all zeros of $B(s,h)$
are real and negative.
\end{conjecture}

Exact rational root isolation applied to the polynomials in \eqref{eq:poly} verifies Conjecture~\ref{conj:roots} for $1\leq s\leq 30$.

\section{Concluding remarks}\label{sec:conclusion}

The Dyck-skeleton model gives the product $N(k,h)\binom{n-\ell h}{2k}$ for the joint enumeration of RNA structures by base pairs and hairpins. The Narayana number counts the skeletons, while the binomial coefficient counts the ways of inserting unpaired bases into their gaps. Summing over these statistics expresses the RNA numbers in terms of the Narayana numbers and the even columns of Pascal's triangle.

The same insertion principle shows that the triangles associated with different minimum hairpin lengths are column shifts of one array. For fixed excess length $s$, the rows of this array are polynomials of degree $s$ with leading coefficient $C_{s+1}/s!$. It would be interesting to find a direct combinatorial explanation of this coefficient and to prove Conjecture~\ref{conj:roots}. Further restrictions on RNA structures, such as restrictions on stack lengths, may also be studied by imposing additional conditions on the insertion gaps.

\paragraph{Supplementary material.}

An interactive research companion illustrates the Dyck skeletons,
the insertion of unpaired bases, and the enumeration by base pairs
and hairpins. It also generates the hairpin triangles for
$\ell=1,2,3$, demonstrates the column shifts, and provides
computational verification by direct enumeration for
$0\leq n\leq 11$. The source code and a standalone offline
version are available at
\url{https://github.com/ifeyinwamadu-a11y/RNA-Dyck-Narayana}.

\section{Acknowledgment}\label{sec:ack}

The author expresses her profound gratitude to her doctoral 
advisor, Dr.~Asamoah Nkwanta, for his exceptional mentorship, 
invaluable guidance, unwavering support and insightful 
mathematical discussions. His expertise in Riordan arrays 
and RNA combinatorics has been instrumental in shaping 
the author's research direction, mathematical development, 
and the realization of this work.

The author used ChatGPT (OpenAI) for searching the literature, verifying bibliographic details, and checking the formulas and tables of this paper by computer enumeration.The author independently reviewed and verified the results 
and assumes full responsibility for the mathematical content, 
originality, and integrity of the manuscript.

\bigskip
\hrule
\bigskip

\noindent 2020 {\it Mathematics Subject Classification}: Primary 05A15; Secondary 05A19, 92D20.

\noindent \emph{Keywords:} RNA secondary structure, Dyck path, Narayana number, hairpin, lattice path.

\bigskip
\hrule
\bigskip

{\raggedright
\noindent (OEIS sequences \seqnum{A000108}, \seqnum{A000225}, \seqnum{A000566}, \seqnum{A001006}, \seqnum{A001263}, \seqnum{A001793}, \seqnum{A004148}, \seqnum{A004149}, \seqnum{A007318}, \seqnum{A023421}, \seqnum{A089741},\seqnum{A064645}, \seqnum{A404143}, and \seqnum{A404144}.)
\par}

\bigskip
\hrule
\bigskip

\end{document}